\documentclass[11pt,a4paper]{article}

\usepackage{graphicx}%\usepackage{graphicx}
\usepackage{subcaption}
\usepackage{multirow}%
\usepackage{amsmath,amssymb,amsfonts}%
\usepackage{amsthm}%
\usepackage{mathrsfs}%
\usepackage[title]{appendix}%
\usepackage{xcolor}%
\usepackage{textcomp}%
\usepackage{manyfoot}%
\usepackage{booktabs}%
\usepackage{algorithm}%
\usepackage{algorithmicx}%
\usepackage{algpseudocode}%
\usepackage{listings}%
\usepackage{breqn}
\usepackage{float}
\allowdisplaybreaks
\usepackage{geometry}
\newtheorem{theorem}{Theorem}
\newtheorem{Lemma}{Lemma}
\newtheorem{proposition}{Proposition}
\newtheorem{corollary}{Corollary}

\theoremstyle{definition}
\newtheorem{definition}{Definition}
\newtheorem{remark}{Remark}

\title{Box dimension of the Graph of harmonic
functions and the comparability of domains of energy on the Vicsek fractal}

\author{
Harsha Gopalakrishnan\thanks{Department of Mathematics, SRM Institute of Science and Technology, Kattankulathur, Chennai, Tamil Nadu-603203, India.
Email: \texttt{harshagopal3@gmail.com}\\
The first author was supported by the Prime Minister's Research Fellowship (PMRF ID: 3201486), Government of India.}
 \and
  Srijanani Anurag Prasad\thanks{Department of Mathematics and Statistics, Indian Institute of Technology Tirupati, Tirupati, Andhra Pradesh-517619, India.
Email: \texttt{srijanani@iittp.ac.in}}
}

\date{}

\begin{document}

\maketitle

\begin{abstract}
The oscillatory behaviour and geometric complexity of harmonic functions associated with the family of Dirichlet energy forms on the Vicsek fractal are investigated. Quantitative estimates for the Oscillation of harmonic functions on arbitrary cells of the Vicsek fractal are established, and these estimates are subsequently employed to derive bounds for the box-counting dimension of their graphs. It is shown that the resulting dimension bounds are independent of the parameter defining the underlying energy form. Furthermore, the comparability of the corresponding domains of finite-energy functions is established, while it is demonstrated that the associated energy functionals are, in general, not comparable. As a consequence, bounds for the box-counting dimension of the graphs of arbitrary finite-energy functions on the Vicsek fractal are obtained. These results provide a unified understanding of the relationship between the family of energy forms, harmonic functions, and the geometric properties of finite-energy functions on the Vicsek fractal.
\end{abstract}

\section{Introduction}\label{sec1}

 One of the fundamental concepts in fractal analysis is the study of harmonic functions, which arise naturally as solutions of the Laplace equation or, equivalently, as minimisers of the Dirichlet energy. Harmonic functions play a fundamental role in the investigation of analytic, probabilistic, and geometric properties of fractals and have therefore received considerable attention over the past several decades. Their regularity, oscillatory behaviour, and dimensional characteristics have been extensively studied on a variety of self-similar sets, leading to a deeper understanding of analysis on fractal spaces. The present paper deals with the oscillatory behaviour and dimensional analysis of harmonic functions on the Vicsek fractal.

The study of harmonic functions has mostly concentrated on the fundamental example in analysis on fractals, namely the Sierpinski gasket. Several analytic properties of harmonic functions on Sierpinski spaces have been studied in \cite{qiu2013mean, qiu2019mean,wu2020mean}, while their dimensional analysis has been investigated in detail in \cite{sahu2020box,gopalakrishnan2024box}. For more details on Laplacians, Dirichlet forms, and harmonic functions, the reader is referred to \cite{kigami2001analysis}. These studies have established important connections between fractal analysis and fractal geometry.

Compared with the Sierpiński gasket, considerably less attention has been devoted to the Vicsek fractal. Nevertheless, the Vicsek fractal possesses a rich analytical structure and admits a family of Dirichlet energy forms introduced by Metz~ \cite{metz1993many}, obtained by assigning different conductances to the diagonals of the initial Graph. Each energy form determines a corresponding harmonic structure and an associated class of harmonic functions. Although the analytical properties of harmonic functions corresponding to the standard energy form have been investigated previously in\cite{constantin2009analysis}, a systematic study encompassing the entire family of energy forms has not been carried out. In particular, the oscillatory behaviour and geometric properties of harmonic functions associated with these energy forms remain largely unexplored. 

The relationship among different energy forms on the Vicsek fractal also raises several natural questions. It is of interest to determine whether the corresponding domains of finite-energy functions depend on the parameter defining the energy form and whether the associated energies are mutually comparable. Answers to these questions provide further insight into the structure of Dirichlet forms on the Vicsek fractal and their influence on the geometric behaviour of finite-energy functions.

The present work is devoted to investigating these questions. Quantitative estimates for the Oscillation of harmonic functions corresponding to the family of Dirichlet energy forms are established, and these estimates are subsequently employed to derive bounds for the box-counting dimension of their graphs. It is shown that these bounds are independent of the parameter defining the energy form. Furthermore, the comparability of the corresponding domains of finite-energy functions is established, whereas the associated energy functionals are shown not to be comparable in general. As a consequence, bounds for the box-counting dimension of the graphs of arbitrary finite-energy functions on the Vicsek fractal are obtained.

The organisation of the paper is as follows. In section \ref{prelim}, the construction of the Vicsek fractal, the family of energy forms, and the associated harmonic extension matrices are introduced. %Although there is a well-developed theory of energy forms and harmonic functions on general post-critically finite fractals, we provide an explicit description of harmonic functions using harmonic extension matrices corresponding to each energy form in the case of the Vicsek fractal. The main part of the paper is devoted to the oscillatory and dimensional properties of functions on the Vicsek fractal, particularly harmonic functions. 
Oscillation estimates for harmonic functions are established in section \ref{Oscillation}. %examines the Oscillation of harmonic functions on the cells of the Vicsek fractal, while 
Bounds for the box-counting dimension of the graphs of harmonic functions are derived in section \ref{box_cng_dim}. %investigates the box-counting dimension of their graphs. 
The comparability of the domains of finite-energy functions is investigated in section ~\ref{energy_reln}, where bounds for the box-counting dimension of finite-energy functions are also obtained.
\section{Preliminaries}\label{prelim}
\par
The Vicsek fractal is a planar fractal constructed on a square iteratively. The construction of the Vicsek fractal and basic concepts such as graph energy and harmonic functions on it are discussed in this section.
\subsection{The Vicsek fractal}
The Vicsek fractal is a post-critically finite self-similar set generated by an iterated function system consisting of five contractive similarities.
\par
\begin{figure}
    \centering
    \includegraphics[width=\linewidth]{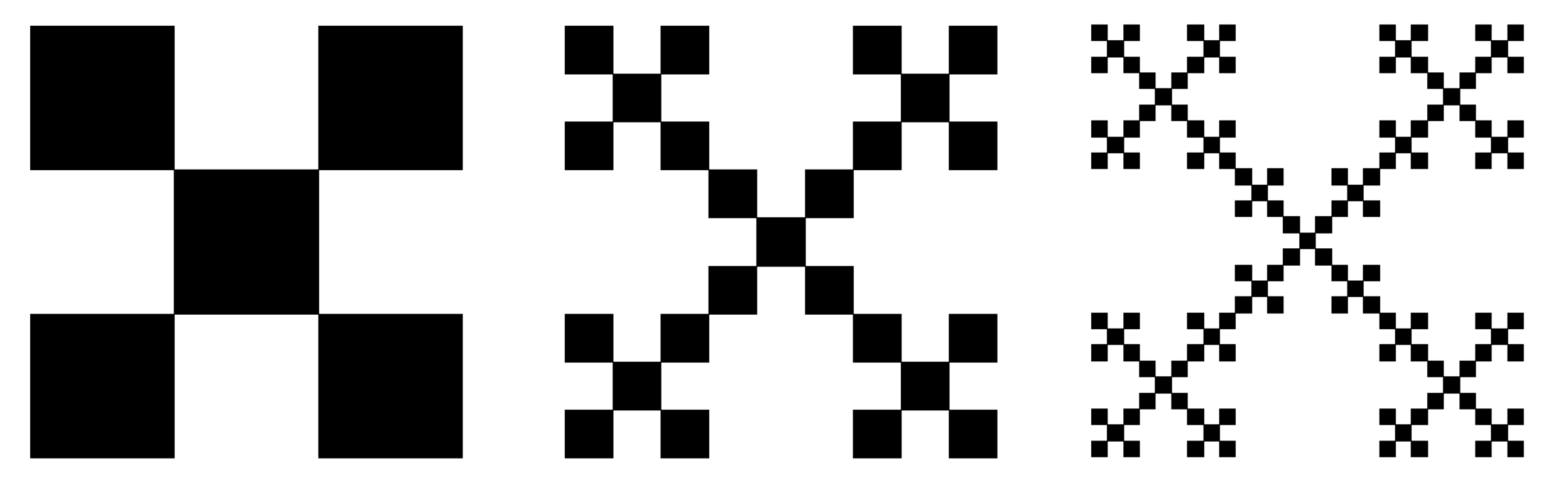}
    \caption{The first three stages in the construction of the Vicsek fractal}
    \label{vic_3stage}
\end{figure}

Let $I=[0,1]\times [0,1]$ denotes the unit square in ${\mathbb{R}^2}$. For $1\leq i\leq 5$, define the maps $F_i:I\to I$ as $F_1(x,y)=\frac{1}{3}(x,y)$; $F_2(x,y)=\frac{1}{3}(x,y)+(0,\frac{2}{3})$; $F_3(x,y)=\frac{1}{3}(x,y)+(\frac{2}{3},\frac{2}{3})$; $F_4(x,y)=\frac{1}{3}(x,y)+(\frac{2}{3},0)$ and $F_5(x,y)=\frac{1}{3}(x,y)+(\frac{1}{3},\frac{1}{3})$. Clearly, each $F_i$ is a contractive similarity with contraction ratio $\frac{1}{3}$. By Hutchinson \cite{hutchinson1981fractals}, there exists a unique compact set $V\subseteq I$ such that $V=\bigcup\limits_{i=1}^5F_i(V)$, which is called the Vicsek fractal. The first three stages of the Vicsek fractal are given in Fig. \ref{vic_3stage}.

\subsection{Graph approximations}
An alternative way to construct the Vicsek fractal is as follows: Let $v_i$ denote the fixed point of $F_i$ for $1\leq i\leq 5$. Thus, $v_1=(0,0),\ v_2=(0,1),\ v_3=(1,1),\ v_4=(1,0),\ v_5=(\frac{1}{2},\frac{1}{2})$. Define $V_0=\{v_1,v_2,v_3,v_4\}$. The set $V_0$ is called the boundary of the Vicsek fractal. Define $V_n=\bigcup\limits_{i_1,i_2,\ldots,i_n=1}^{5}F_{i_1}\circ F_{i_2}\circ\ldots\circ F_{i_n}(V_0)$ for $n\geq 1$. Then, $V=\overline{\bigcup\limits_{n=0}^{\infty}V_n}$.

Let $\Sigma=\{1,2,3,4,5\}.$ For each integer $k \geq 1$, let $\Sigma^{k}$ denote the collection of all words of length $k$ over the alphabet $\Sigma$. Thus, every word $w=w_1w_2\ldots w_k$, where $w_i\in\{1,2,3,4,5\}$,  has length $\lvert w\rvert=k$. Associated with each word $w$ is the composition $F_w=F_{w_1}\circ F_{w_2}\circ\ldots\circ F_{w_k}$. The set $F_w(V)$ is called a $k$-cell. The elements of the set $F_w(V_0)$ are called the boundary of $F_w(V)$.

The sequence of graph approximations is defined inductively. Let $\Gamma_0$ denote the complete Graph on $V_0$. If the graph $\Gamma_{m-1}$ on $V_{m-1}$ for $m=1,2,\ldots n$ is already known, the graph $\Gamma_n$ on $V_n$ is defined inductively as follows: $x$ is adjacent to $y$ in $\Gamma_n$, denoted by $x \sim_n y$ if and only if $x=F_i(x')$ and $y=F_i(y')$ with $x'\sim_{n-1}y'$ in $\Gamma_{n-1}$ for some $F_i$, $i\in\{1,2,3,4,5\}$.

\subsection{Energy forms}
A family of Dirichlet energy forms on the Vicsek fractal was introduced by Metz~\cite{metz1993many}.

\begin{figure}
    \centering
    \includegraphics[width=\linewidth]{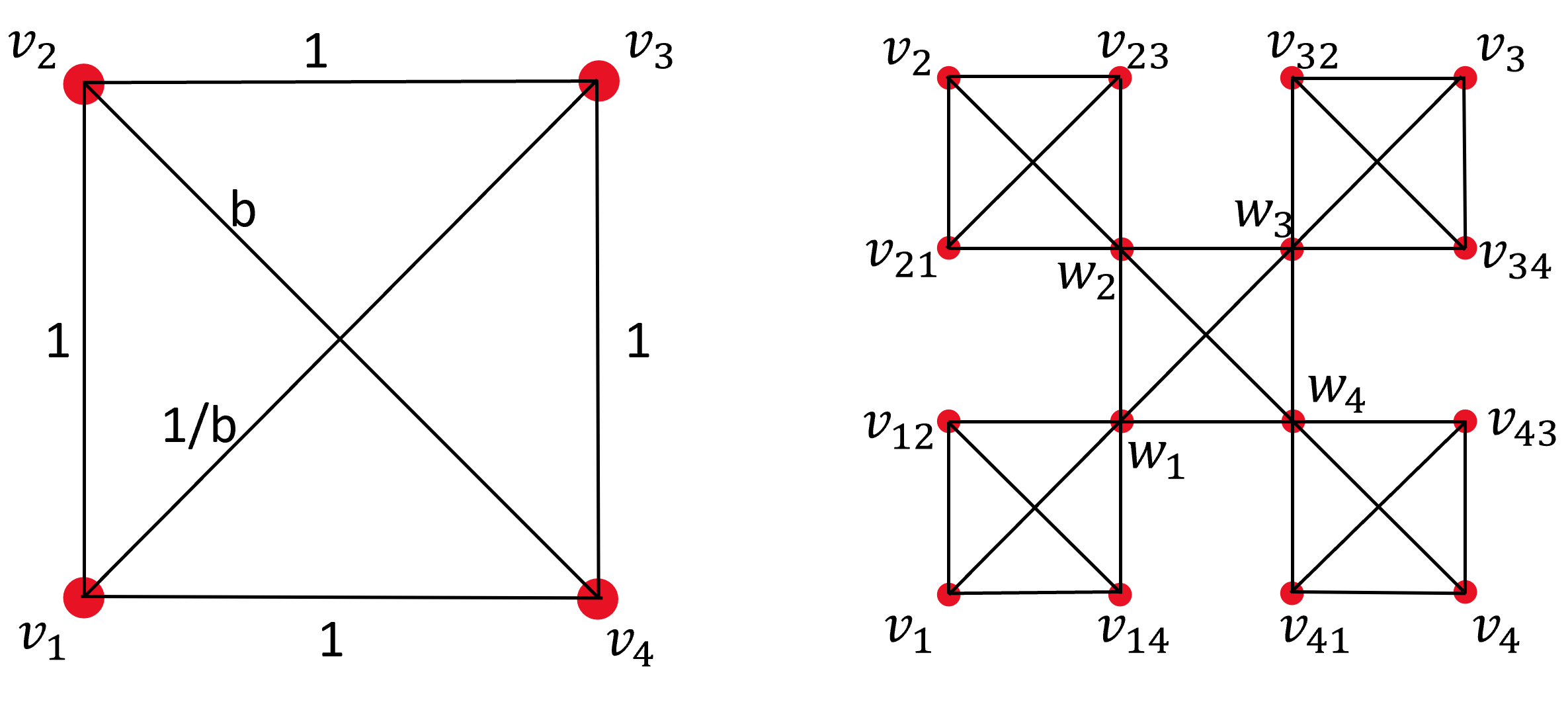}
    \caption{Graph of the energy of the zeroth and first stages}
    \label{energy_graph}
\end{figure}

Let $f$ be a real-valued continuous function defined on the Vicsek fractal $V$ and $b>0$. For each $b>0$, the graph energy at level zero is defined by
\begin{dmath*}
    \varepsilon_0^{b}(f)=(f(v_1)-f(v_2))^2+(f(v_2)-f(v_3))^2+(f(v_3)-f(v_4))^2+(f(v_4)-f(v_1))^2+\frac{1}{b}((f(v_1)-f(v_3))^2)+b((f(v_2)-f(v_4))^2).
\end{dmath*}
For $m\geq 1$, the level-$m$ energy is defined by
\begin{equation}\label{mth_energy}
\begin{split}
    \varepsilon_m^{b}(f)=3^m\Bigg[\sum\limits_{\lvert w\rvert=m}\bigg(\left(f(F_w(v_1)-f(F_w(v_2))\right)^2+\left(f(F_w(v_2)-f(F_w(v_3))\right)^2\\
    \hspace{1cm}+\left(f(F_w(v_3)-f(F_w(v_4))\right)^2+ \left(f(F_w(v_4)-f(F_w(v_1))\right)^2\\
     \hspace{1cm}+\frac{1}{b}\left(f(F_w(v_1))-f(F_w(v_3))\right)^2+b\left(f(F_w(v_2)-f(F_w(v_4))\right)^2\bigg)\Bigg],
     \end{split}
\end{equation}
This is essentially the case where the initial conductance on the edges of $\Gamma_0$ is chosen to be $1$ along the sides of the square and $b$ and $\frac{1}{b}$ along the diagonals. In this case, the renormalisation factor corresponding to each $F_i(V)$ is $\frac{1}{3}$, for $i=1,2,3,4,5$. The pictorial representation of graph energy for the zeroth and first stages is given in Fig. \ref{energy_graph}. 
 The presence of the inverse of the renormalisation factor, $3^m$, in Eq.\eqref{mth_energy} ensures that $\{\varepsilon_m^b(f): m=0,1,2,3,\ldots\}$ is an increasing sequence for any continuous function and a constant sequence for harmonic extension (the minimiser of energy). For more details on conductance and renormalisation factor, one can refer \cite{strichartz2006differential,kigami2001analysis}. 
 
The energy of $f$ is defined as  
\begin{equation}\label{energy_eqn}
    \varepsilon^b(f)=\lim\limits_{m\to\infty}\varepsilon_m^b(f).
\end{equation} 
The limit of the sequence given by Eq.\eqref{energy_eqn} can be either finite or infinite. For each $b>0$, define $\mathrm{dom}(\varepsilon^b)=\{f: V\to \mathbb{R}: f \text{ is continuous and } \varepsilon^b(f)<\infty\}$, the collection of all continuous functions with finite energy with respect to $b$. $\mathrm{dom}(\varepsilon^b)$ is called the domain of energy with respect to $b$, and $f\in\mathrm{dom}(\varepsilon^b)$ is called a function of finite energy with respect to $b$. It is clear that the space $\mathrm{dom}(\varepsilon^b)$ is a subset of $\mathcal{C}(V)=\{f:V\to\mathbb{R}: f \text{ continuous}\}$.  
 
\subsection{Harmonic functions}
For any given function values at the boundary $V_0$, there exists a unique function $h^b\in\mathrm{dom}(\varepsilon^b)$ such that $\varepsilon_m^b(h^b)=\varepsilon_{m-1}^{b}(h^b)$ for all $m\geq 1$. Such a function is called the harmonic function corresponding to the energy $\mathrm{dom}(\varepsilon^b)$. Equivalently, $h^{\,b}$ is the unique extension of the prescribed boundary data that minimises the graph energy at every level. Consequently, the values of a harmonic function on each first-level cell are obtained by solving the corresponding energy minimisation problem. The resulting linear transformations are represented by the harmonic extension matrices,
which are given below:\\
\begin{align*}
   & A_1^b=\frac{1}{6(b+1)}\begin{bmatrix}
    6(b+1)&0&0&0\\5+4b&b&1&b\\2(2+b)&2b&2&2b\\5+4b&b&1&b
\end{bmatrix}, \quad 
A_2^b=\frac{1}{6(b+1)}\begin{bmatrix}
     1&4+5b&1&b\\0&6(b+1)&0&0\\1&4+5b&1&b\\2&2(1+2b)&2&2b
\end{bmatrix},
\end{align*}
\begin{align*}
&A_3^b=\frac{1}{6(b+1)}\begin{bmatrix}
   2&2b&2(2+b)&2b\\1&b&5+4b&b\\0&0&6(b+1)&0\\1&b&5+4b&b 
\end{bmatrix}, \quad
A_4^b=\frac{1}{6(b+1)}\begin{bmatrix}
     1&b&1&4+5b\\2&2b&2&2(1+2b)\\1&b&1&4+5b\\0&0&0&6(b+1)
\end{bmatrix},
\end{align*}
and 
$A_5^b=\frac{1}{3(b+1)}\begin{bmatrix}
     2+b&b&1&b\\1&1+2b&1&b\\1&b&2+b&b\\1&b&1&1+2b
\end{bmatrix}$. %where $A_i^b$ is the harmonic extension matrix corresponding to the cell $F_i(V)$ for $i=1,2,3,4,5$.
For any word $w=w_1w_2\ldots w_n$, define $A_w^b=A^b_{w_n}A^b_{w_{n-1}}\ldots A^b_{w_1}$.  The harmonic extension on an arbitrary n-cell is therefore given by  $h^b\rvert _{F_w(V_0)}=A_w^b h^b\rvert_{V_0}$. This recursive representation will be employed throughout the subsequent sections in the derivation of oscillation estimates and dimension bounds.
\par
\begin{figure}[H]
    \centering

    \begin{subfigure}{0.48\textwidth}
        \centering
        \includegraphics[width=\textwidth]{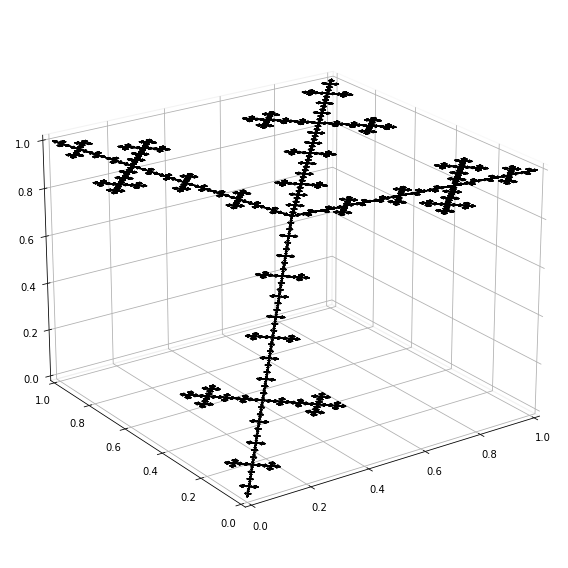}
        \caption{Harmonic function with boundary values $h^1(v_1)=0,h^1(v_2)=1,h^1(v_3)=1,$ and $h^1(v_4)=1$.}
        \label{figure1}
    \end{subfigure}
    \hfill
    \begin{subfigure}{0.48\textwidth}
        \centering
        \includegraphics[width=\textwidth]{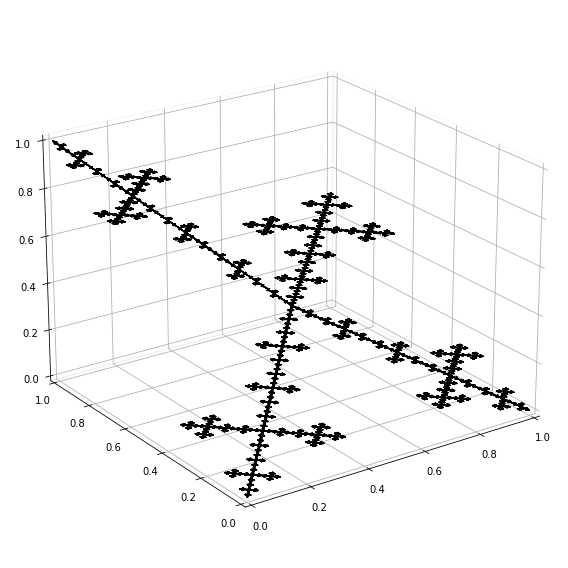}
        \caption{Harmonic function with boundary values $h^1(v_1)=0,h^1(v_2)=1,h^1(v_3)=0.5,$ and $h^1(v_4)=0$.}
        \label{figure2}
    \end{subfigure}

    \caption{Graphical representation of two harmonic functions for $b=1$.}
    \label{fig:main1}
\end{figure}

Graphical representations of two harmonic functions for $b=1$ are provided in Fig. \nolinebreak \ref{fig:main1}.

\section{Oscillation of harmonic functions}\label{Oscillation}

Oscillation estimates are the key ingredient for estimating the covering numbers of the Graph and, hence, its box dimension. The Oscillation of the harmonic function $h^b\in\mathrm{dom}(\varepsilon^b)$ in various level cells is examined in this section. The results in this section are useful for determining the box-counting dimension of the Graph of harmonic functions.

From here on, the case $  b \leq 1 $ will be considered without loss of generality. That means $0<b\leq 1$. The case of $b>1$ falls into this restricted case by rotating $V$ about $90^0$ and considering $b'=\frac{1}{b}<1$.
\begin{definition}
    The Oscillation of a function $f: V\to\mathbb{R}$ on a subset $A$ of $V$ is the difference between the maximum and minimum values of $f$ on $A$, and it is denoted by $\mathrm{Osc}(f, A)$.
\end{definition}
The following maximum principle is repeatedly used to estimate oscillations on the cells of the Vicsek fractal. %The Proposition \ref{max_pri} states the maximum principle.
\begin{proposition}\label{max_pri}\cite{strichartz2006differential}
   The maximum and minimum values of a harmonic function on $V$ are attained at the boundary $V_0$.
\end{proposition}
The oscillation of harmonic function $h^b$ corresponding to $\mathrm{dom}(\varepsilon^b)$ on various $1$-cells in $V$ is examined in the Lemma \ref{case1}.
\begin{Lemma}\label{case1}
    Let $h^b$ be a harmonic function corresponding to the energy $\varepsilon^b$. Then,
    \begin{enumerate}
        \item $\mathrm{Osc}(h^b,F_i(V))=|h^b(v_i)-h^b(w_i)|$ for $i=1,2,3,4$.
        \item $\mathrm{Osc}(h^b,F_5(V))=h^b(w_k)-h^b(w_l)$, where the indices $k$ and $l$ are such that $\max\limits_{x\in V} h^b(x)=h^b(v_k)$ and   $\min\limits_{x\in V} h^b(x)=h^b(v_l)$ for some $k,l\in\{1,2,3,4\}$.
    \end{enumerate}
\end{Lemma} 
\begin{proof}
    For simplicity of notation, let $h^b(v_i)=x_i$ for $i=1,2,3,4$. 
    \begin{enumerate}
        \item   Using the harmonic extension matrix $A_1^b$ corresponding to $F_1(V)$, one obtains
    \begin{align*}
        |h^b(v_1)-h^b(w_1)|&=\left\lvert x_1-\frac{1}{6(b+1)}[2(2+b)x_1+2bx_2+2x_3+2bx_4]\right\rvert\\ 
          &=\frac{1}{3(b+1)}\left\lvert(2b+1)x_1-bx_2-x_3-bx_4\right\rvert \\
        |h^b(v_1)-h^b(v_{12})|&=|h^b(v_1)-h^b(v_{14})|\\&=\left\lvert x_1-\frac{1}{6(b+1)}[(5+4b)x_1+bx_2+x_3+bx_4]\right\rvert\\ 
          &=\frac{1}{6(b+1)}\left\lvert(2b+1)x_1-bx_2-x_3-bx_4\right\rvert 
    \end{align*}
    \begin{align*}
        |h^b(v_{12})-h^b(w_{1})|&=|h^b(v_{14})-h^b(w_{1})|\\&=\frac{1}{6(b+1)}| ((5+4b)x_1+bx_2+x_3+bx_4)\\
        &\hspace{2cm}-(2(2+b)x_1+2bx_2+2x_3+2bx_4)|\\ 
          &=\frac{1}{6(b+1)}\left\lvert(2b+1)x_1-bx_2-x_3-bx_4\right\rvert \\
        |h^b(v_{12})-h^b(v_{14})|&=0.
    \end{align*}
Since the harmonic function satisfies the maximum principle, 
\begin{align*}
    \mathrm{Osc}(h^b,F_1(V))&=\max\{ |h^b(v_1)-h^b(w_1)|,|h^b(v_1)-h^b(v_{12})|,|h^b(v_1)-h^b(v_{14})|,\\
    &\hspace{1.7cm}|h^b(v_{12})-h^b(w_{1})|,|h^b(v_{14})-h^b(w_{1})|,|h^b(v_{12})-h^b(v_{14})|\} \\
    &=|h^b(v_1)-h^b(w_1)|.
\end{align*}
Similarly, the harmonic extension matrices $A_i^b$ corresponding to $F_i(V)$, for $i=2,3,4$, gives
\begin{align*}
\begin{split}
    \mathrm{Osc}(h^b,F_2(V))&=|h^b(v_2)-h^b(w_2)|=\frac{1}{3(b+1)}\left\lvert -x_1+(b+2)x_2-x_3-bx_4\right\rvert\\
    \mathrm{Osc}(h^b,F_3(V))&=|h^b(v_3)-h^b(w_3)|=\frac{1}{3(b+1)}\left\lvert -x_1-bx_2+(2b+1)x_3-bx_4\right\rvert \text{ and }\\
    \mathrm{Osc}(h^b,F_4(V))&=|h^b(v_4)-h^b(w_4)|=\frac{1}{3(b+1)}\left\lvert -x_1-bx_2-x_3+(b+2)x_4\right\rvert.
\end{split}
\end{align*}
\item Again, since $A_5^b$ is the harmonic extension matrix corresponding to the cell $F_5(V)$, a simple calculation gives
\begin{align*}
    |h^b(w_i)-h^b(w_j)|=\frac{1}{3}|x_i-x_j| \text{ for } i\neq j \text{ and } i,j\in\{1,2,3,4\}.
\end{align*}
Hence, 
\begin{align*}
     \mathrm{Osc}(h^b,F_5(V))&=\max\{ |h^b(w_i)-h^b(w_j)| : \hspace{0.1cm}i\neq j, i,j\in\{1,2,3,4\}\}\\&=h^b(w_k)-h^b(w_l).
\end{align*}  
\end{enumerate}
\end{proof}
The estimates obtained in the above Lemma can be extended recursively to cells of arbitrary level. The following Theorem establishes an exponential decay estimate for the Oscillation of harmonic functions at the cell level.
%The relation between the oscillation of a harmonic function $h^b$ on an $m$-cell $F_w(V)$ and the oscillation of $h^b$ on $V$ in terms of $b$ is given in the following Theorem. 
\begin{theorem}\label{osc_cell}
   The oscillation of a harmonic function $h^b$ corresponding to the energy $\varepsilon^b$ on an $m$-cell $F_w(V)$ and on $V$ satisfies the following inequality:
   \begin{equation*}
       \mathrm{Osc}(h^b,F_w(V))\leq \left(\frac{b+2}{3(b+1)}\right)^m\mathrm{Osc}(h^b,V).
   \end{equation*}
\end{theorem}
\begin{proof}
    Without loss of generality, assume $0<b\leq 1$. Hence $2b+1\leq b+2$. Also, let $h^b(v_i)=x_i$ for $i=1,2,3,4$.
    
   The proof of the Theorem is obtained by mathematical induction on $|w|$. 
    When $|w|=1$, substitution of the oscillation formulas obtained in Lemma \ref{case1} gives
    \begin{align*}
        \mathrm{Osc}(h^b,F_1(V))&=|h^b(v_1)-h^b(w_1)|\\
        &=\frac{1}{3(b+1)}\left\lvert(2b+1)x_1-bx_2-x_3-bx_4\right\rvert\\
        &=\frac{1}{3(b+1)}\left\lvert b(x_1-x_2)+b(x_1-x_4)+(x_1-x_3)\right\rvert\\
        &\leq\frac{1}{3(b+1)}\left[ b \text{ Osc}(h^b,V)+b \text{ Osc}(h^b,V)+\text{ Osc}(h^b,V)\right]\\
        &=\frac{2b+1}{3(b+1)}\mathrm{Osc}(h^b,V)
        \leq \frac{b+2}{3(b+1)}\mathrm{Osc}(h^b,V)\text{ and }\\
         \mathrm{Osc}(h^b,F_2(V))&=|h^b(v_2)-h^b(w_2)|\\
         &=\frac{1}{3(b+1)}\left\lvert -x_1+(b+2)x_2-x_3-bx_4\right\rvert\\
         &=\frac{1}{3(b+1)}\left\lvert (x_2-x_1)+(x_2-x_3)+b(x_2-x_4)\right\rvert\\
         &\leq\frac{b+2}{3(b+1)}\mathrm{Osc}(h^b,V).
    \end{align*}
A similar calculation provides
\begin{align*}
     \mathrm{Osc}(h^b,F_3(V))\leq \frac{b+2}{3(b+1)}\mathrm{Osc}(h^b,V)\text{ and }
     \mathrm{Osc}(h^b,F_4(V))\leq \frac{b+2}{3(b+1)}\mathrm{Osc}(h^b,V).
\end{align*}
Also, if $\max\limits_{x\in V} h^b(x)=h^b(v_k)$ and   $\min\limits_{x\in V} h^b(x)=h^b(v_l)$ for some $k,l\in\{1,2,3,4\}$, 
\begin{align*}
     \mathrm{Osc}(h^b,F_5(V))=h^b(w_k)-h^b(w_l)
     =\frac{1}{3}(h^b(v_k)-h^b(v_l))
     =\frac{1}{3}\mathrm{Osc}(h^b,V)
     \leq \frac{b+2}{3(b+1)}\mathrm{Osc}(h^b,V).
\end{align*}
Now, assume the Theorem holds for all $ w$ with $|w|=m-1$. That means, if $w$ is a word of length $m-1$,  
\begin{equation*}
       \mathrm{Osc}(h^b,F_w(V))\leq \left(\frac{b+2}{3(b+1)}\right)^{m-1}\mathrm{Osc}(h^b,V).
\end{equation*}
\textbf{Claim:} When $|w|=m$, $ \mathrm{Osc}(h^b,F_w(V))\leq \left(\frac{b+2}{3(b+1)}\right)^{m}\mathrm{Osc}(h^b,V)$.\\
Let $w=w_1w'$ where $w'=w_2w_3\ldots w_m$ and $w_i\in\{1,2,3,4,5\}$ for $i=1,2,\ldots,m$. It follows from the definition of the iterated function system that
$F_w(V)$ is a first-level cell of $F_{w'}(V)$. Using a similar argument as in the case of $|w|=1$, it can be concluded that 
\begin{equation*}
    \mathrm{Osc}(h^b,F_{w_1w'}(V))\leq \frac{b+2}{3(b+1)}\mathrm{Osc}(h^b,F_{w'}(V)).
\end{equation*}
for each $w_1\in\{1,2,3,4,5\}$. Thus,
\begin{align*}
           \mathrm{Osc}(h^b,F_w(V))=\mathrm{Osc}(h^b,F_{w_1w'}(V))
           &\leq \frac{b+2}{3(b+1)}\mathrm{Osc}(h^b,F_{w'}(V))\\
           &\leq \left(\frac{b+2}{3(b+1)}\right)^m\mathrm{Osc}(h^b,V).
\end{align*}
The last step follows from the induction argument, and the Theorem is proved.
\end{proof}
%Denote the boundary points of $F_w(V)$ by $\{q_1,q_2,q_3,q_4\}$
\begin{corollary}\label{oscsumcor}
     For any $0<b\leq 1$ 
    \begin{equation}\label{Osc_sum1}
       \sum\limits_{|w|=m}\mathrm{Osc}(h^b,F_w(V))\leq \left(\frac{5(b+2)}{3(b+1)}\right)^m\mathrm{Osc}(h^b,V). 
   \end{equation}
\end{corollary}
\begin{proof}
Since the number of words $w$ of length $m$ is $5^m$, the result follows easily from Theorem \ref{osc_cell} by summing over all words of length $m$.  
\end{proof}

\section{Box-counting dimension of the graph of harmonic functions}\label{box_cng_dim}
%In this section, the bounds for the box-counting dimension of the Graph of harmonic functions $h^b$ corresponding to each $\varepsilon^b$, $0<b\leq 1$, are discussed, which in turn provides the bounds corresponding to each $b>0$. 
This section is devoted to the estimation of the box-counting dimension of the graphs of harmonic functions corresponding to the family of Dirichlet energy forms on the Vicsek fractal. The oscillation estimates established in the previous section are employed to estimate the number of mesh cubes required to cover the Graph of a harmonic function. These covering estimates subsequently yield bounds for the box-counting dimension.

The notion of box-counting dimension provides a quantitative measure of the geometric complexity of a subset of Euclidean space. The following definition is recalled for completeness. 
\begin{definition}\cite{falconer2004fractal}
    The lower and upper box-counting dimensions of a subset $F$ of $\mathbb{R}^n$ are given by
    \begin{equation*}\nonumber
        \underline{\mathrm{dim}_B}(F)=\liminf\limits_{\delta\to 0} \frac{\log N_\delta(F)}{-\log \delta} \text{   and   }
        \overline{\mathrm{dim}_B}(F)=\limsup\limits_{\delta\to 0} \frac{\log N_\delta(F)}{-\log \delta} 
    \end{equation*}
    respectively, where $N_{\delta}(F)$ is the number of $\delta$-mesh cubes that intersects with $F$. The box-counting dimension of $F$ is given by 
    \begin{equation}\label{box_dim}
        \mathrm{dim}_B(F)=\lim\limits_{\delta\to 0}\frac{\log N_{\delta}(F)}{-\log\delta}
    \end{equation}
   whenever this limit exists.
\end{definition}
The following well-known property of box-counting dimension under Lipschitz mappings is required in the proof of the main result of this section. 
\begin{theorem}\cite{falconer2004fractal}\label{Falconer_thm}
    Let $F \subseteq \mathbb{R}^n $ and let $P: F \to \mathbb{R}^m$ be a Lipschitz continuous function.
Then $\underline{\mathrm{dim}_B}P(F) \leq \underline{\mathrm{dim}_B}F$ and $\overline{\mathrm{dim}_B}P(F) \leq\overline{\mathrm{dim}_B}F$.
\end{theorem}

Throughout the paper, it is assumed that the limit in \ref{box_dim} exists; hence, the box-counting dimension of the Graph of functions under consideration exists. If the limit does not exist, all the results can be modified in terms of the lower and upper box-counting dimensions.

Although Corollary \ref{oscsumcor} provides an upper bound for Oscillation at cells of a fixed level, a sharper estimate is required to obtain an improved upper bound for the box-counting dimension. The following Lemma establishes such an estimate.

%Corollary \ref{oscsumcor} can be used to get an upper bound for the number of boxes required to cover the graph of harmonic function. But the bound $\left(\frac{5(b+2)}{3(b+1)}\right)^m\mathrm{Osc}(h^b,V)$ in Eq. \eqref{Osc_sum1} can be replaced by a better bound $\left(\frac{7}{3}\right)^m\mathrm{Osc}(h^b,V) $ as given in the following Lemma. It is obvious that, $\left(\frac{7}{3}\right)^m\mathrm{Osc}(h^b,V) \leq \left(\frac{5(b+2)}{3(b+1)}\right)^m\mathrm{Osc}(h^b,V)$, since $b\leq 1$.
\begin{Lemma}
    For any $0<b\leq 1$ 
   \begin{equation*}%\label{Osc_sum2}
       \sum\limits_{|w|=m}\mathrm{Osc}(h^b,F_w(V))\leq \left(\frac{7}{3}\right)^m\mathrm{Osc}(h^b,V). 
   \end{equation*} 
\end{Lemma}
\begin{proof}
The proof proceeds by mathematical induction on the level of the cells. For simplicity, let $h^b(v_i)=x_i$ for $i=1,2,3,4$. %The proof is based on the  Mathematical induction on $|w|=m$.
When $|w|=1$,
\begin{align*}
\sum\limits_{|w|=1}\mathrm{Osc}(h^b,F_w(V))&=\mathrm{Osc}(h^b,F_1(V))+\mathrm{Osc}(h^b,F_2(V))+\mathrm{Osc}(h^b,F_3(V))\\
&\hspace{1cm}+\mathrm{Osc}(h^b,F_4(V))+\mathrm{Osc}(h^b,F_5(V))\\
             &=\frac{1}{3(b+1)}\Big(\left\lvert b(x_1-x_2)+b(x_1-x_4)+(x_1-x_3)\right\rvert\\
             &\hspace{1cm}+
           \left\lvert (x_2-x_1)+(x_2-x_3)+b(x_2-x_4)\right\rvert\\
          &\hspace{1cm}+\left\lvert (x_3-x_1)+b(x_3-x_2)+b(x_3-x_4)\right\rvert\\
          &\hspace{1cm}+ 
             |(x_4-x_1)+b(x_4-x_2)+(x_4-x_3)|\Big)
           +\frac{1}{3}\mathrm{Osc}(h^b,V)\\
           &\leq \frac{1}{3(b+1)}\Big( (b+1)|x_1-x_2|+2|x_1-x_3|+(b+1)|x_1-x_4|\\
           &\hspace{0.6cm}+(b+1)|x_2-x_3|+2b|x_2-x_4|
           +(b+1)|x_3-x_4|\Big)+\frac{1}{3}\mathrm{Osc}(h^b,V)\\
           &\leq \frac{6b+6}{3(b+1)}\mathrm{Osc}(h^b,V)+\frac{1}{3}\mathrm{Osc}(h^b,V)\\
           &=\frac{7}{3}\mathrm{Osc}(h^b,V).
    \end{align*}
Now, assume that 
   \begin{equation*}
       \sum\limits_{|w|=m-1}\mathrm{Osc}(h^b,F_w(V))\leq \left(\frac{7}{3}\right)^{m-1}\mathrm{Osc}(h^b,V). 
   \end{equation*}
   Let $w$ be a word of length $m$ and let $w=w_1w'$, where $w_1\in\{1,2,3,4,5\}$ and $w'$ is a word of length $m-1$. By a similar proof as in the case of $|w|=1$, it is easy to observe that 
   \begin{align*}
        \sum\limits_{|w_1|=1}\mathrm{Osc}(h^b,F_{w_1}( F_{w'}(V)))\leq \frac{7}{3}\mathrm{Osc}(h^b,F_{w'}(V)).
   \end{align*}
   Hence
 \begin{equation*}
 \begin{split}
 \sum\limits_{|w|=m}\mathrm{Osc}(h^b,F_w(V))&=\sum\limits_{|w'|=m-1}\sum\limits_{|w_1|=1}\mathrm{Osc}(h^b,F_{w_1w'}(V))
       \\&\leq \sum\limits_{|w'|=m-1}\frac{7}{3}\mathrm{Osc}(h^b,F_{w'}(V))
       \leq \left(\frac{7}{3}\right)^m\mathrm{Osc}(h^b,V). 
       \end{split}
   \end{equation*}   
\end{proof}
The oscillation estimate obtained in the above Lemma now allows us to estimate the covering numbers of the Graph of a harmonic function. The resulting estimate yields bounds for its box-counting dimension.

%The bounds for the box-counting dimension of the graph harmonic function $h^b$, corresponding to various domains of energy $\varepsilon^b$, is examined in the next Theorem. It is observed that the obtained bounds are independent of the value of $b$.
\begin{theorem}\label{dim_harm}
    Let $h^b$ be a harmonic function corresponding to $\varepsilon^b$ for $0<b\leq 1$. Then,  
    \begin{equation*}
         \frac{\log 5}{\log 3}\leq \mathrm{dim}_B\left(\mathrm{Gr}(h^b)\right)\leq \frac{\log 7}{\log 3},
    \end{equation*}
 where $\mathrm{dim}_B\left(\mathrm{Gr}(h^b)\right)$ is the box-counting dimension of the graph of $h^b$.
\end{theorem}
\begin{proof}
The graph of $h^b$ is given by, ${Gr}(h^b)=\{(x,y,h^b(x,y)) : (x,y)\in V\}$.
Consider the natural projection map $P:\mathrm{Gr}(h^b)\to V$ defined by
\begin{equation*}
    P(x,y,h^b(x,y))=(x,y).
\end{equation*}
 Clearly, $P$ is a Lipschitz map. Since the existence of the box-counting dimension is assumed,  by Theorem \ref{Falconer_thm}, \begin{math}
    \mathrm{dim}_BP(Gr(h^b)) \leq \mathrm{dim}_B(Gr(h^b)),
\end{math}
Also, $P(Gr(h^b))=V$, hence \begin{math}
    \mathrm{dim}_B V \leq \mathrm{dim}_B (Gr(h^b))\implies \frac{\log 5}{\log 3}\leq \mathrm{dim}_B (Gr(h^b)). 
\end{math}

To obtain the upper estimate, the Graph is covered by cubes of side length $3^{-m}$. For each $m$-cell $F_w(V)$, the number of cubes intersecting the Graph is bounded above by  $2+\frac{\mathrm{Osc}(h^b, F_w(V))}{1/3^m}$. Hence, an upper bound for the number of $\frac{1}{3^m}$-mesh cubes that intersect with the graph of $h^b$ is
  \begin{align*}
  \sum\limits_{|w|=m}\left(2+\frac{\mathrm{Osc}(h^b,F_w(V))}{1/3^m}\right)&=
      2\times 5^m+\frac{\sum\limits_{|w|=m}\mathrm{Osc}(h^b,F_w(V))}{1/3^m}\\
      &\leq 2\times 5^m+3^m \left(\frac{7}{3}\right)^m\mathrm{Osc}(h^b,V)\\
      &=2\times 5^m+7^m\mathrm{Osc}(h^b,V).
  \end{align*}
  Hence, 
  \begin{equation*}
      \text{dim}_B(Gr(h^b))\leq\lim\limits_{m\to\infty} \frac{\log(2\times 5^m+7^m\mathrm{Osc}(h^b,V))}{-\log(1/3^m)}=\frac{\log 7}{\log 3}.
  \end{equation*}
Thus,    $\frac{\log5}{\log 3}\leq \text{dim}_B(Gr(h^b))\leq \frac{\log 7}{\log 3}$.
\end{proof}

\section{Comparability of various domains of energy on the Vicsek fractal and box dimension of functions of finite energy}\label{energy_reln}
This section is devoted to comparing the family of Dirichlet energy forms on the Vicsek fractal. Since the harmonic functions considered in the preceding sections are associated with different energy forms, it is natural to investigate whether the corresponding domains of finite-energy functions depend on the parameter defining the energy. The answer to this question is shown to be affirmative in the sense that all energy domains coincide, although the associated energy functionals are not mutually comparable. As a consequence, bounds for the box-counting dimension of the graphs of arbitrary finite-energy functions are also obtained.

%Since different energy forms generate different harmonic extensions, it is natural to ask whether their energy domains coincide. In this section, the relation between the various domains of energy, $\mathrm{dom}(\varepsilon^b)$ corresponding to different values of $b>0$, is examined. From Section \ref{prelim}, it is noted that $\mathrm{dom}(\varepsilon^b)$ over constants is a Hilbert space. In fact, $\mathrm{dom}(\varepsilon^b)$ is found to be the same space irrespective of the value of $b$. This observation helps us obtain bounds on the box-counting dimension of the Graph of functions of finite energy.

The following Theorem establishes that the domains of finite-energy functions corresponding to different energy forms are identical. This result shows that the parameter defining the energy form does not affect the underlying function space.
\begin{theorem}\label{same space}
Let $b_1,b_2>0$ with $b_1\neq b_2$. Then,
    $\mathrm{dom}(\varepsilon^{b_1})=\mathrm{dom}(\varepsilon^{b_2})$. 
\end{theorem}
\begin{proof}
    Without loss of generality, assume that $b_1<b_2$. For any $f\in \mathcal{C}(V)$ and  $m\geq 0$, consider,
\begin{align*}
    \varepsilon_m^{b_1}(f)&=3^mb_1\Bigg[\sum\limits_{\lvert w\rvert=m}\frac{1}{b_1}\left(f(F_w(v_1))-f(F_w(v_2))\right)^2+\frac{1}{b_1}\left(f(F_w(v_2))-f(F_w(v_3))\right)^2\\&\hspace{0.6cm}+\frac{1}{b_1}\left(f(F_w(v_3))-f(F_w(v_4))\right)^2 + \frac{1}{b_1}\left(f(F_w(v_4))-f(F_w(v_1))\right)^2\\
    &\hspace{0.6cm}+\frac{1}{b_1^2}\left(f(F_w(v_1))-f(F_w(v_3))\right)^2+\left(f(F_w(v_2))-f(F_w(v_4))\right)^2\Bigg]\\
    &\geq 3^mb_1\Bigg[\sum\limits_{\lvert w\rvert=m}\frac{1}{b_2}(f(F_w(v_1))-f(F_w(v_2)))^2+\frac{1}{b_2}\left(f(F_w(v_2))-f(F_w(v_3))\right)^2\\&\hspace{0.6cm}+\frac{1}{b_2}\left(f(F_w(v_3))-f(F_w(v_4))\right)^2 + \frac{1}{b_2}\left(f(F_w(v_4))-f(F_w(v_1))\right)^2\\&\hspace{0.6cm}+\frac{1}{b^2_2}\left(f(F_w(v_1))-f(F_w(v_3))\right)^2+\left(f(F_w(v_2))-f(F_w(v_4))\right)^2\Bigg]=
    \frac{b_1}{b_2}\varepsilon_m^{b_2}(f).
\end{align*}
On the other hand,
\begin{align*}
    \varepsilon_m^{b_1}(f)&=\frac{3^m}{b_1}\Bigg[\sum\limits_{\lvert w\rvert=m}b_1\left(f(F_w(v_1))-f(F_w(v_2))\right)^2+b_1\left(f(F_w(v_2))-f(F_w(v_3))\right)^2\\
    &\hspace{0.6cm}+b_1\left(f(F_w(v_3))-f(F_w(v_4))\right)^2 + b_1\left(f(F_w(v_4))-f(F_w(v_1))\right)^2\\
    &\hspace{0.6cm}+\left(f(F_w(v_1))-f(F_w(v_3))\right)^2+b_1^2\left(f(F_w(v_2))-f(F_w(v_4))\right)^2\Bigg]\\
    &\leq \frac{3^m}{b_1}\Bigg[\sum\limits_{\lvert w\rvert=m}b_2\left( (f(F_w(v_1))-f(F_w(v_2))\right)^2+b_2\left(f(F_w(v_2))-f(F_w(v_3))\right)^2\\
    &\hspace{0.6cm}+b_2\left(f(F_w(v_3))-f(F_w(v_4))\right)^2 + b_2\left(f(F_w(v_4))-f(F_w(v_1))\right)^2+\\
    &\hspace{0.6cm}\left(f(F_w(v_1))-f(F_w(v_3))\right)^2+b_2^2\left(f(F_w(v_2))-f(F_w(v_4))\right)^2\Bigg]\\
    &=\frac{b_2}{b_1}\varepsilon_m^{b_2}(f).
\end{align*}
Hence, for any $m\geq 0$, \begin{equation*}
    \varepsilon_m^{b_1}(f)\leq \frac{b_2}{b_1}\varepsilon_m^{b_2}(f)\leq \frac{b_2^2}{b_1^2}\varepsilon_m^{b_1}(f) \text{ and }\\
    \varepsilon_m^{b_2}(f)\leq \frac{b_2}{b_1}\varepsilon_m^{b_1}(f)\leq \frac{b_2^2}{b_1^2}\varepsilon_m^{b_2}(f). 
\end{equation*}
As $m\to\infty$, 
\begin{equation*}
    \varepsilon^{b_1}(f)\leq \frac{b_2}{b_1}\varepsilon^{b_2}(f)\leq \frac{b_2^2}{b_1^2}\varepsilon^{b_1}(f) \text{ and }\\
    \varepsilon^{b_2}(f)\leq \frac{b_2}{b_1}\varepsilon^{b_1}(f)\leq \frac{b_2^2}{b_1^2}\varepsilon^{b_2}(f). 
\end{equation*}
Thus \begin{math}
     \varepsilon^{b_1}(f)<\infty\iff \varepsilon^{b_2}(f)<\infty
\end{math}. In other words, 
     $f\in \mathrm{dom}(\varepsilon^{b_1})$ if and only if $f\in \mathrm{dom}(\varepsilon^{b_2})$.
\end{proof}

\begin{remark}
Theorem~\ref{same space} shows that the underlying domain of finite-energy functions is independent of the parameter defining the energy form. Consequently, the notation $\operatorname{dom}(\varepsilon)$ will be used whenever the particular choice of parameter is immaterial.
%    Whenever necessary, without any confusion, the notation $\mathrm{dom}(\varepsilon)$ is used instead of $\mathrm{dom}(\varepsilon^b)$ for any $b> 0$ since they are essentially the same space. Also, a function $f$ is said to be a function of finite energy if $f\in\mathrm{dom}(\varepsilon)$.
\end{remark}

Although Theorem~\ref{same space} establishes that the domains of finite-energy functions coincide, it does not imply that the corresponding energy functionals are comparable. This naturally leads to the following question.  
%If $f \in dom(\varepsilon)$, are the values of $\varepsilon^{b_1}(f)$ and $\varepsilon^{b_2}(f)$ for distinct values of $b_1$ and $b_2$ related? %The answer is found to be negative, i.e., there exist functions $f_1$ and $f_2$ in $\mathrm{dom}(\varepsilon)$ such that $\varepsilon^{b_1}(f_1)>\varepsilon^{b_2}(f_1)$ and $\varepsilon^{b_1}(f_2)<\varepsilon^{b_2}(f_2)$.

\emph{\textbf{Question:} Are the values of $\varepsilon^{\,b_1}(f)$ and $\varepsilon^{\,b_2}(f)$ comparable for every} \( f\in\operatorname{dom}(\varepsilon)? \) 

The following discussion shows that, in general, no such comparison is possible.
 
Consider the harmonic functions $h^{b_1}$ and $h^{b_2}$ corresponding to the energies $\varepsilon^{b_1}$ and $\varepsilon^{b_2}$ respectively with the boundary conditions as follows: 
 $h^{b_i}(v_1)=h^{b_i}(v_3)=x$ and $h^{b_i}(v_2)=h^{b_i}(v_4)=y$ for $i=1,2$ with $x\neq y$. The boundary points and the conductance are as represented in Fig.\ref{energy_graph}. Then $h^{b_1},h^{b_2}\in\mathrm{dom}(\varepsilon^{b_1})=\mathrm{dom}(\varepsilon^{b_2})=\mathrm{dom}(\varepsilon)$. Also,
 \begin{equation}\label{Eq1}
     \varepsilon^{b_1}(h^{b_1})=\varepsilon^{b_2}(h^{b_2})=4(x-y)^2.
 \end{equation} 
  Since $h^{b_1}$ is the unique harmonic function corresponding to the energy $\varepsilon^{b_1}$ with the given boundary values and $h^{b_2}$ is an arbitrary extension, 
 \begin{equation}\label{Eq2}
     \varepsilon^{b_1}(h^{b_1})<\varepsilon^{b_1}(h^{b_2}),
 \end{equation}
 Combining Eqns. \eqref{Eq1} and \eqref{Eq2},   
 \begin{equation*}
     \varepsilon^{b_2}(h^{b_2})<\varepsilon^{b_1}(h^{b_2}).
 \end{equation*}
 Similarly, 
 \begin{equation*}
     \varepsilon^{b_1}(h^{b_1})<\varepsilon^{b_2}(h^{b_1}).
 \end{equation*}
Thus, it is proved that the energy of the functions of finite energy with respect to different domains of energy are not related.

Having established the structure of the common energy domain, it is natural to investigate operations that preserve finite energy. The following Theorem shows that the composition of a finite-energy function with a Lipschitz mapping again has finite energy. 
\begin{theorem}\label{fn_enb}
     Let $f\in\mathrm{dom}(\varepsilon)$ and $s:\mathbb{R}\to\mathbb{R}$ be a Lipschitz map, say $|s(x)-s(y)|\leq k|x-y|$ for all $x,y\in\mathbb{R}$ and some fixed $k>0$. Then, $s\circ f\in \mathrm{dom}(\varepsilon)$.
\end{theorem}
\begin{proof}
By Theorem~\ref{same space}, the energy domains corresponding to all admissible values of the parameter coincide. It is therefore sufficient to consider the case $b=1$.

Let $f\in\mathrm{dom}(\varepsilon^1)$, then $\varepsilon^1(f)<\infty$.
         For any $m\geq 0$, consider
         \begin{align*}
          \varepsilon_m^1(s\circ f)=\sum\limits_{x\sim_m y}3^m \lvert s\circ f(x)-s\circ f(y)\rvert^2
             \leq\sum\limits_{x\sim_m y}3^m k^2\lvert f(x)-f(y)\rvert^2
             =k^2 \varepsilon_m^1(f).
         \end{align*}
    Hence $\varepsilon^1(s\circ f)\leq k^2\varepsilon^1(f)<\infty$ as $m\to\infty$.  
\end{proof}
Theorem \ref{fn_enb} immediately yields the following consequence.
\begin{remark}
    It is obvious that the results of Theorem \ref{fn_enb} hold if $s$ is a contractive map, non-expansive map, Banach contraction, $\phi$-contraction, Matkowski contraction, and so on. For a vast amount of literature on various contraction maps, refer to \cite{rhoades1977comparison,jachymski2007nonlinear}.
\end{remark}
\begin{remark}
    The converse of Theorem \ref{fn_enb} does not hold in general, as illustrated by the following examples. 
    
    If $f$ is any function having infinite energy, then $s\circ f$ can have finite or infinite energy.
    \begin{enumerate}
        \item Let $s$ be a constant, then $s\circ f$ is a constant and hence $s\circ f$ is a harmonic function. Thus, $s\circ f\in \mathrm{dom}(\varepsilon)$.
        \item Let $s=\frac{x}{2}$. Then 
        \begin{equation}\nonumber
    \begin{split}
        \varepsilon^1_m(s\circ f) =\frac{1}{4}\sum\limits_{x\sim_m y}3^m
    \lvert f(x)-f(y)\rvert^2=\frac{1}{4}\varepsilon^1_m(f).
    \end{split}
\end{equation}
Since $f$ is of infinite energy, $\varepsilon^1_m(f)\to\infty$ as $m\to\infty$. Thus, $\varepsilon^1_m(s\circ f)\to\infty$ as $m\to\infty$ giving $s\circ f\not\in\mathrm{dom}(\varepsilon)$.
\end{enumerate}
\end{remark}
The comparability of the energy domains established in Theorem~\ref{same space} enables the derivation of dimension estimates for arbitrary finite-energy functions. The following Theorem extends the dimension estimates obtained for harmonic functions to the entire energy domain.
\begin{theorem}
    Let $f\in\mathrm{dom}(\varepsilon)$. Then  $\frac{\log 5}{\log 3}\leq \mathrm{dim}_B\left(\mathrm{Gr}(f)\right)\leq \frac{\log 75}{\log 9}$, where $\mathrm{dim}_B\left(\mathrm{Gr}(f)\right)$ is the box-counting dimension of the graph of $f$.
\end{theorem}
\begin{proof}
    The proof for the lower bound %,  $\frac{\log 5}{\log 3}$  of $ \mathrm{dim}_B\left(\mathrm{Gr}(f)\right)$  
    follows by the same projection argument employed in the proof of Theorem \ref{dim_harm}. It therefore remains to establish the upper bound.
    
    Since $f\in\mathrm{dom}(\varepsilon)=\mathrm{dom}(\varepsilon^1)$, 
    \begin{align*}
    \begin{split}
         |f(F_w(v_i))-f(F_w(v_j))|^2& \leq\frac{1}{3^m}3^m\sum\limits_{\lvert w\rvert=m}\sum\limits_{\substack{i,j=1\\i\neq j}}^4\left(f(F_w(v_i)-f(F_w(v_j))\right)^2\\
         &=\frac{1}{3^m}\varepsilon^1_m(f)\leq \frac{1}{3^m}\varepsilon^1(f),
    \end{split}
    \end{align*}
for a word $w$ of length $m$ and $i,j\in\{1,2,3,4\}$ with $i\neq j$.  Thus \begin{math}
    |f(F_w(v_i))-f(F_w(v_j))|\leq \frac{1}{3^{m/2}}\sqrt{\varepsilon^1(f)}.
\end{math}
Hence, an upper bound for the number of $\frac{1}{3^m}$-mesh cubes that intersect with the graph of $f$ corresponding to $V_m$ is given by \begin{dmath*}
    \sum\limits_{|w|=m}\left(2+\frac{
    (1/3^{m/2})\sqrt{\varepsilon^1(f)}}{1/3^m}\right)=2\times 5^m+75^{m/2}\sqrt{\varepsilon^1(f)}.
\end{dmath*}
An upper bound for the box-counting dimension of the Graph of $f$ is
\begin{align*}
    \mathrm{dim}_B\left(\mathrm{Gr}(f)\right)=\lim\limits_{m\to\infty}\frac{\log\left(2\times 5^m+75^{m/2}\sqrt{\varepsilon^1(f)}\right)}{-\log(1/3^m)}=\frac{\log 75}{\log 9}.
\end{align*}
\end{proof}
\section{Conclusion}
%In this study, some characteristics of harmonic functions that correspond to various domains of energy are investigated, including OscillaOscillatione box-counting dimension. Besides, the comparability of different energy domains on the Vicsek fractal and the relation between the energies of functions corresponding to different domains of energy are also discussed.

The oscillatory and geometric properties of harmonic functions associated with the family of Dirichlet energy forms on the Vicsek fractal have been investigated. Quantitative oscillation estimates have been established and employed to derive bounds for the box-counting dimension of the graphs of harmonic functions. It has also been shown that the corresponding domains of finite-energy functions coincide, although the associated energy functionals are not mutually comparable. As a consequence, bounds for the box-counting dimension of the graphs of arbitrary finite-energy functions have been obtained.

The results provide further insight into the relationship between Dirichlet energy forms, harmonic functions, and the geometric complexity of functions on the Vicsek fractal. Possible directions for future research include determining sharper dimension estimates and extending the present methods to generalised Vicsek fractals and other post-critically finite self-similar sets.

\section*{Acknowledgments}
The first author acknowledges the financial support provided by the Prime Minister's Research Fellowship (PMRF ID: 3201486) during the course of this work. The author also gratefully acknowledges the Indian Institute of Technology Tirupati for providing an excellent research environment in which this work was carried out.

\bibliographystyle{plain}
\bibliography{bibliography}

\end{document}